\documentclass[12pt]{article}

\usepackage{amsmath,amssymb,amsthm,amscd,a4wide,upref}

\usepackage[enableskew]{youngtab}
\usepackage{ytableau}

\usepackage{hyperref}
\hypersetup{colorlinks,citecolor=blue,filecolor=black,linkcolor=blue,urlcolor=blue}

\usepackage{lmodern}     
\usepackage[T1]{fontenc}

\begin{document}


\newcommand{\non}{\nonumber}
\newcommand{\scl}{\scriptstyle}
\newcommand{\sclnearrow}{{\scl\nearrow}\ts}
\newcommand{\scloplus}{{\scl\bigoplus}}
\newcommand{\wt}{\widetilde}
\newcommand{\wh}{\widehat}
\newcommand{\ot}{\otimes}
\newcommand{\fand}{\quad\text{and}\quad}
\newcommand{\Fand}{\qquad\text{and}\qquad}
\newcommand{\ts}{\,}
\newcommand{\tss}{\hspace{1pt}}
\newcommand{\lan}{\langle\ts}
\newcommand{\ran}{\ts\rangle}
\newcommand{\vl}{\tss|\tss}
\newcommand{\qin}{q^{-1}}
\newcommand{\tpr}{t^{\tss\prime}}
\newcommand{\spr}{s^{\tss\prime}}
\newcommand{\di}{\partial}
\newcommand{\hra}{\hookrightarrow}
\newcommand{\antiddots}
    {\underset{\displaystyle\cdot\quad\ }
    {\overset{\displaystyle\quad\ \cdot}{\cdot}}}
\newcommand{\dddots}
    {\underset{\displaystyle\quad\ \cdot}
    {\overset{\displaystyle\cdot\quad\ }{\cdot}}}
\newcommand{\atopn}[2]{\genfrac{}{}{0pt}{}{#1}{#2}}

\newcommand{\su}{s^{}}
\newcommand{\vac}{\mathbf{1}}
\newcommand{\vacf}{\tss|0\rangle}
\newcommand{\BL}{ {\overline L}}
\newcommand{\BE}{ {\overline E}}
\newcommand{\BP}{ {\overline P}}
\newcommand{\BT}{ {\overline T}}
\newcommand{\oPhi}{ {\overline \Phi}}
\newcommand{\oY}{ {\overline Y}}
\newcommand{\ovp}{ {\overline \vp}}
\newcommand{\opsi}{ {\overline \psi}}
\newcommand{\ol}{\overline}
\newcommand{\pr}{^{\tss\prime}}
\newcommand{\ba}{\bar{a}}
\newcommand{\bb}{\bar{b}}
\newcommand{\eb}{\bar{e}}
\newcommand{\bi}{\bar{\imath}}
\newcommand{\bj}{\bar{\jmath}}
\newcommand{\bk}{\bar{k}}
\newcommand{\bl}{\bar{l}}
\newcommand{\hb}{\mathbf{h}}
\newcommand{\gb}{\mathbf{g}}
\newcommand{\For}{\qquad\text{or}\qquad}
\newcommand{\OR}{\qquad\text{or}\qquad}
\newcommand{\emp}{\mbox{}}


\newcommand{\U}{{\rm U}}
\newcommand{\Z}{{\rm Z}}
\newcommand{\ZY}{{\rm ZY}}
\newcommand{\Ar}{{\rm A}}
\newcommand{\Br}{{\rm B}}
\newcommand{\Cr}{{\rm C}}
\newcommand{\Fr}{{\rm F}}
\newcommand{\Mr}{{\rm M}}
\newcommand{\Sr}{{\rm S}}
\newcommand{\Prm}{{\rm P}}
\newcommand{\Lr}{{\rm L}}
\newcommand{\Ir}{{\rm I}}
\newcommand{\Jr}{{\rm J}}
\newcommand{\Qr}{{\rm Q}}
\newcommand{\Rr}{{\rm R}}
\newcommand{\X}{{\rm X}}
\newcommand{\Y}{{\rm Y}}
\newcommand{\DY}{ {\rm DY}}
\newcommand{\Or}{{\rm O}}
\newcommand{\SO}{{\rm SO}}
\newcommand{\GL}{{\rm GL}}
\newcommand{\cri}{{\rm cri}}
\newcommand{\Spr}{{\rm Sp}}
\newcommand{\Zr}{{\rm Z}}
\newcommand{\ev}{{\rm ev}}
\newcommand{\Pf}{{\rm Pf}}
\newcommand{\Ann}{{\rm{Ann}\ts}}
\newcommand{\Norm}{{\rm Norm\tss}}
\newcommand{\Ad}{{\rm Ad}}
\newcommand{\SY}{{\rm SY}}
\newcommand{\Pff}{{\rm Pf}\tss}
\newcommand{\Hf}{{\rm Hf}\tss}
\newcommand{\trts}{{\rm tr}\ts}
\newcommand{\otr}{{\rm otr}}
\newcommand{\row}{{\rm row}}
\newcommand{\End}{{\rm{End}\ts}}
\newcommand{\Mat}{{\rm{Mat}}}
\newcommand{\Hom}{{\rm{Hom}}}
\newcommand{\id}{{\rm id}}
\newcommand{\middd}{{\rm mid}}
\newcommand{\ch}{{\rm{ch}\ts}}
\newcommand{\ind}{{\rm{ind}\ts}}
\newcommand{\Normts}{{\rm{Norm}\ts}}
\newcommand{\mult}{{\rm{mult}}}
\newcommand{\per}{{\rm per}\ts}
\newcommand{\sgn}{{\rm sgn}\ts}
\newcommand{\sign}{{\rm sign}\ts}
\newcommand{\qdet}{{\rm qdet}\ts}
\newcommand{\sdet}{{\rm sdet}\ts}
\newcommand{\Ber}{{\rm Ber}\ts}
\newcommand{\inv}{{\rm inv}\ts}
\newcommand{\inva}{{\rm inv}}
\newcommand{\grts}{{\rm gr}\ts}
\newcommand{\grpr}{{\rm gr}^{\tss\prime}\ts}
\newcommand{\degpr}{{\rm deg}^{\tss\prime}\tss}
\newcommand{\Cond}{ {\rm Cond}\tss}
\newcommand{\Symm}{{\rm{sym}}}
\newcommand{\Fun}{{\rm{Fun}\ts}}
\newcommand{\Rep}{{\rm{Rep}\ts}}
\newcommand{\sh}{{\rm{sh}}}
\newcommand{\weight}{{\rm{wt}\ts}}
\newcommand{\chara}{{\rm{char}\ts}}
\newcommand{\diag}{ {\rm diag}}
\newcommand{\Bos}{ {\rm Bos}}
\newcommand{\Ferm}{ {\rm Ferm}}
\newcommand{\cdet}{ {\rm cdet}}
\newcommand{\rdet}{ {\rm rdet}}
\newcommand{\imm}{ {\rm imm}}
\newcommand{\ad}{ {\rm ad}}
\newcommand{\tr}{ {\rm tr}}
\newcommand{\gr}{ {\rm gr}\tss}
\newcommand{\str}{ {\rm str}}
\newcommand{\loc}{{\rm loc}}
\newcommand{\Gr}{{\rm G}}

\newcommand{\twobar}{{\bar 2}}
\newcommand{\threebar}{{\bar 3}}


\newcommand{\AAb}{\mathbb{A}\tss}
\newcommand{\CC}{\mathbb{C}}
\newcommand{\KK}{\mathbb{K}\tss}
\newcommand{\QQ}{\mathbb{Q}\tss}
\newcommand{\SSb}{\mathbb{S}\tss}
\newcommand{\TT}{\mathbb{T}\tss}
\newcommand{\ZZ}{\mathbb{Z}\tss}
\newcommand{\Sbb}{\mathbb{S}}
\newcommand{\ZZb}{\mathbb{Z}}


\newcommand{\Ac}{{\mathcal A}}
\newcommand{\Bc}{{\mathcal B}}
\newcommand{\Cc}{{\mathcal C}}
\newcommand{\Cl}{{\mathcal Cl}}
\newcommand{\Dc}{{\mathcal D}}
\newcommand{\Ec}{{\mathcal E}}
\newcommand{\Fc}{{\mathcal F}}
\newcommand{\Jc}{{\mathcal J}}
\newcommand{\Gc}{{\mathcal G}}
\newcommand{\Hc}{{\mathcal H}}
\newcommand{\Lc}{{\mathcal L}}
\newcommand{\Nc}{{\mathcal N}}
\newcommand{\Xc}{{\mathcal X}}
\newcommand{\Yc}{{\mathcal Y}}
\newcommand{\Oc}{{\mathcal O}}
\newcommand{\Pc}{{\mathcal P}}
\newcommand{\Qc}{{\mathcal Q}}
\newcommand{\Rc}{{\mathcal R}}
\newcommand{\Sc}{{\mathcal S}}
\newcommand{\Tc}{{\mathcal T}}
\newcommand{\Uc}{{\mathcal U}}
\newcommand{\Vc}{{\mathcal V}}
\newcommand{\Wc}{{\mathcal W}}
\newcommand{\Zc}{{\mathcal Z}}
\newcommand{\HC}{{\mathcal {HC}}}


\newcommand{\asf}{\mathsf a}
\newcommand{\bsf}{\mathsf b}
\newcommand{\csf}{\mathsf c}
\newcommand{\nsf}{\mathsf n}


\newcommand{\Sym}{\mathfrak S}
\newcommand{\h}{\mathfrak h}
\newcommand{\q}{\mathfrak q}
\newcommand{\n}{\mathfrak n}
\newcommand{\m}{\mathfrak m}
\newcommand{\p}{\mathfrak p}
\newcommand{\gl}{\mathfrak{gl}}
\newcommand{\oa}{\mathfrak{o}}
\newcommand{\spa}{\mathfrak{sp}}
\newcommand{\osp}{\mathfrak{osp}}
\newcommand{\g}{\mathfrak{g}}
\newcommand{\kgot}{\mathfrak{k}}
\newcommand{\agot}{\mathfrak{a}}
\newcommand{\bgot}{\mathfrak{b}}
\newcommand{\sll}{\mathfrak{sl}}
\newcommand{\f}{\mathfrak{f}}
\newcommand{\z}{\mathfrak{z}}
\newcommand{\Zgot}{\mathfrak{Z}}


\newcommand{\al}{\alpha}
\newcommand{\be}{\beta}
\newcommand{\ga}{\gamma}
\newcommand{\de}{\delta}
\newcommand{\De}{\Delta}
\newcommand{\Ga}{\Gamma}
\newcommand{\ep}{\epsilon}
\newcommand{\ee}{\epsilon^{}}
\newcommand{\ve}{\varepsilon}
\newcommand{\ls}{\ts\lambda\ts}
\newcommand{\vk}{\varkappa}
\newcommand{\vs}{\varsigma}
\newcommand{\vt}{\vartheta}
\newcommand{\ka}{\kappa}
\newcommand{\vp}{\varphi}
\newcommand{\la}{\lambda}
\newcommand{\La}{\Lambda}
\newcommand{\si}{\sigma}
\newcommand{\ta}{\theta}
\newcommand{\ze}{\zeta}
\newcommand{\om}{\omega}
\newcommand{\Om}{\Omega}
\newcommand{\up}{\upsilon}


\newtheorem{thm}{Theorem}[section]
\newtheorem{lemma}[thm]{Lemma}
\newtheorem{prop}[thm]{Proposition}
\newtheorem{cor}[thm]{Corollary}
\newtheorem{conj}[thm]{Conjecture}

\theoremstyle{definition}
\newtheorem{definition}[thm]{Definition}
\newtheorem{example}[thm]{Example}

\theoremstyle{remark}
\newtheorem{remark}[thm]{Remark}

\newcommand{\bth}{\begin{thm}}
\renewcommand{\eth}{\end{thm}}
\newcommand{\bpr}{\begin{prop}}
\newcommand{\epr}{\end{prop}}
\newcommand{\ble}{\begin{lemma}}
\newcommand{\ele}{\end{lemma}}
\newcommand{\bco}{\begin{cor}}
\newcommand{\eco}{\end{cor}}
\newcommand{\bex}{\begin{example}}
\newcommand{\eex}{\end{example}}
\newcommand{\bde}{\begin{definition}}
\newcommand{\ede}{\end{definition}}
\newcommand{\bre}{\begin{remark}}
\newcommand{\ere}{\end{remark}}
\newcommand{\bcj}{\begin{conj}}
\newcommand{\ecj}{\end{conj}}

\renewcommand{\theequation}{\arabic{section}.\arabic{equation}}

\numberwithin{equation}{section}


\newcommand{\bpf}{\begin{proof}}
\newcommand{\epf}{\end{proof}}


\def\beql#1{\begin{equation}\label{#1}}

\newcommand{\bal}{\begin{aligned}}
\newcommand{\eal}{\end{aligned}}
\newcommand{\beq}{\begin{equation}}
\newcommand{\eeq}{\end{equation}}
\newcommand{\ben}{\begin{equation*}}
\newcommand{\een}{\end{equation*}}

\title{\Large\bf Super Pfaffian-type central elements and Sugawara operators}

\author{Ming Liu,\quad Alexander Molev\quad
and\quad Jian Zhang}

\date{} 
\maketitle


\begin{abstract}
We construct a distinguished central element of the universal enveloping algebra
for the orthosymplectic Lie superalgebra $\osp_{2m|2n}$. The construction relies on
the explicit formula for the super Pfaffian invariant obtained by Lehrer and Zhang (2017).
We also produce the associated Segal--Sugawara vector as an invariant of the
orthosymplectic vacuum module at the critical level.



\end{abstract}

\section{Introduction}
\label{sec:int}

It is well-known that the Pfaffian-type Casimir element for the orthogonal Lie algebra $\oa_{2m}$
has its super-counterpart as a distinguished element of the center of the
universal enveloping algebra
$\U(\g)$ for the orthosymplectic Lie superalgebra $\g=\osp_{2m|2n}$; see e.g.
the book by
Cheng and Wang~\cite[Sec.~2.2.5]{cw:dr}.
However, an explicit construction
of such central element in $\U(\g)$
in terms of generators of $\g$
appears to have been unavailable in the literature.

On the other hand, the {\em super Pfaffian}, as a polynomial $\g$-invariant,
is known due to the original work of Sergeev~\cite{s:ac, s:aci} and whose explicit expressions were
produced by
Lehrer and Zhang~\cite{lz:io}. We will use their results to construct the
super Pfaffian as the
associated $\g$-invariant
$P$ of the symmetric algebra $\Sr(\g)$; see
Definition~\ref{def:superpf} and Theorem~\ref{thm:psymm}.
Note that a similar approach to the super invariants was used by Luo and Wang~\cite{lw:sw}.

The application of the super-symmetrization map
\ben
\Symm:\Sr(\g)\to \U(\g)
\een
then yields a distinguished element $\Symm\tss P$ of the center $\Zr(\g)$ of $\U(\g)$.
The orthosymplectic version of the Harish-Chandra isomorphism is provided by the map
\beql{hchfin}
\chi:\Zr(\g)\to \La_{2m|2n}
\eeq
which sends any central element $z\in \Zr(\g)$ to its eigenvalue $\chi(z)$ in the
highest weight representation $L(\la_1,\dots,\la_n,\la_{n+1},\dots,\la_{n+m})$.
The image $\La_{2m|2n}$ of the isomorphism \eqref{hchfin} is a subalgebra of the algebra
of polynomials in the shifted variables
\ben
\ell_i=\la_{i}+\rho_i,\qquad i=1,\dots,n+m,
\een
where the $\rho_i$ are the components of the {\em Weyl vector};
see \cite[Sec.~2.2]{cw:dr} and Sec.~\ref{sec:spce} below.
The subalgebra $\La_{2m|2n}$ is generated by
all supersymmetric polynomials in
$\ell_1^2,\dots,\ell_n^2$ and $\ell_{n+1}^2,\dots,\ell_{n+m}^2$,  and
the distinguished polynomial
\beql{polpi}
\Pi=\ell_{n+1}\dots\ell_{n+m}\ts\prod_{i=1}^n\prod_{j=1}^m(\ell_{n+j}^2-\ell_i^2).
\eeq
We will show that the Harish-Chandra image of $\Symm\tss P$ coincides with the polynomial $\Pi$
up to a scalar factor; see Theorem~\ref{thm:cent}.
Furthermore, we use the composition $\Symm_{-1}$ of the embedding
\ben
\Sr(\g)\hra \Sr\big(t^{-1}\g[t^{-1}]\big)
\een
and
the super-symmetrization map
\ben
\Symm:\Sr\big(t^{-1}\g[t^{-1}]\big)\to \U\big(t^{-1}\g[t^{-1}]\big)
\een
to construct a {\em Segal--Sugawara vector} $S=\Symm_{-1}\tss P$ for the
Lie superalgebra $\g$ in Theorem~\ref{thm:ssvector}; see Section~\ref{sec:ssv} for the
relevant definitions.
The vector belongs to the center $\z(\wh\g)$ of the
orthosymplectic affine
vertex algebra at the critical level, also known as the {\em Feigin--Frenkel center}.

The existence of the Segal--Sugawara vector $S$
was a part of \cite[Conjecture~2.4]{mnr:hch} which can now be re-stated in a more precise form;
see the concluding remarks in Section~\ref{sec:ssv}.

\section{Invariants in the symmetric algebra}
\label{sec:is}

We use the
involution $i\mapsto i\pr=2m+2n-i+1$ on
the set $\{1,2,\dots,2m+2n\}$. Set
\ben
\bi=\begin{cases} 1\qquad\text{for}\quad i=1,\dots,n,n',\dots,1',\\
0\qquad\text{for}\quad i=n+1,\dots,(n+1)\pr
\end{cases}
\een
and
\ben
\ta_i=\begin{cases} \phantom{-}1\qquad\text{for}\quad i=1,\dots,2m+n,\\
-1\qquad\text{for}\quad i=2m+n+1,\dots,2m+2n.
\end{cases}
\een

Consider the $\ZZ_2$-graded vector space $V=\CC^{2m|2n}$ over the field of complex numbers with the basis
\ben
e_1,\dots,e_n,e_{n+1},\dots,e_{(n+1)'},e_{n'},\dots,e_{1'},
\een
where the parity of $e_i$ is $\bi$. We have $V=V_{\bar 0}\oplus V_{\bar 1}$,
with
\ben
V_{\bar 0}=\text{span of}\ \ \{e_{n+1},\dots,e_{(n+1)'}\}\fand
V_{\bar 1}=\text{span of}\ \ \{e_1,\dots,e_n,e_{n'},\dots,e_{1'}\}.
\een
Equip $V$ with a nondegenerate
even supersymmetric bilinear form
$(e_i,e_j)=\de_{ij'}\tss\ta_i$ so that its matrix $\ka=[\de_{ij'}\tss\ta_i]$ is antidiagonal.

A standard basis of the general linear Lie superalgebra $\gl_{2m|2n}$ is formed by elements $E_{ij}$
of the parity $\bi+\bj\mod 2$ for $1\leqslant i,j\leqslant 2m+2n$, with the commutation relations
\ben
[E_{ij},E_{kl}]
=\de_{kj}\ts E_{i\tss l}-\de_{i\tss l}\ts E_{kj}\tss(-1)^{(\bi+\bj)(\bk+\bl)}.
\een
For the presentation of the
orthosymplectic Lie superalgebra $\g=\osp_{2m|2n}$
associated with the chosen bilinear form $\ka$ we find that $\g$ can be regarded as
the subalgebra
of $\gl_{2m|2n}$ spanned by the elements
\ben
F_{ij}=E_{ij}-E_{j'i'}\tss(-1)^{\bi\tss\bj+\bj}\ts\ta_i\ta_j.
\een
We have the commutation relations
\ben
\big[ F_{ij}, F_{kl}\big]
    = \de_{jk}F_{il}
- \de_{il}(-1)^{(\bi+\bj)(\bk+\bl)}F_{kj}
-  \de_{ik'}(-1)^{\bi\bj + \bj} \ta_i\ta_j F_{j'l}
+\de_{jl'}(-1)^{\bi\bar{k} +\bj\bar{k}}\ta_i\ta_j  F_{ki'}
\een
and the symmetry property
\beql{symf}
F_{ij}=-F_{j'i'}\tss(-1)^{\bi\tss\bj+\bj}\ts\ta_i\ta_j.
\eeq

\subsection{Super Pfaffian as a polynomial invariant}
\label{subsec:spp}

Now recall the Lehrer--Zhang construction \cite{lz:io} of the super Pfaffian as an invariant
of the polynomial superalgebra. Consider the symmetric algebra $\Sc=\Sr(\CC^{2m}\ot V)$ and identify it
with the supercommutative superalgebra generated by the elements $z_{ai}$
with $a=1,\dots,2m$ and $i=1,\dots,1'$, where the parity of $z_{ai}$ is $\bi$.
The superalgebra $\Sc$ is naturally graded; the degree of each generator
$z_{ai}$ is equal to $1$.
We will refer to
elements of $\Sc$ as super polynomials. The Lie superalgebra $\g$ acts on $\Sc$ by
super derivations with
\beql{gact}
F_{ij}\tss z_{ak}=\de_{kj}\ts z_{ai}-\de_{ki'}\ts z_{aj'}(-1)^{\bi\bj+\bj}\ts \ta_i\ta_j.
\eeq

The restriction of the
bilinear form $\ka$ to \(V_{\bar{0}}\) (resp. \(V_{\bar{1}}\)) is symmetric
(resp. skew symmetric), and so we can consider the corresponding orthogonal group
\(\operatorname{O}(V_{\bar{0}})\) and symplectic group
\(\operatorname{Sp}(V_{\bar{1}})\). Let \(G=\operatorname{OSp}(V)\) be the
Harish-Chandra super pair
\ben
G=(G_0,\g),\qquad G_0=\operatorname{O}(V_{\bar{0}})\times\operatorname{Sp}(V_{\bar{1}}).
\een
Denote by
\(\mathcal{S}^\g\) and \(\mathcal{S}^G\) the subalgebras of
\(\g\)-invariants and $G$-invariants in \(\mathcal{S}\), respectively.
Then
\(\mathcal{S}^\g\) is stable under the action of
$G_0$, and
\beql{decin}
\mathcal{S}^{\g}
=
\mathcal{S}^G
\oplus
\mathcal{S}^{G,\det},
\eeq
where
\ben
\mathcal{S} ^{G,\det}
=
\{f\in\mathcal{S}^{\g}
\mid g(f)=\det(g)f\quad\text{for all}\quad g\in G_0\};
\een
see \cite[Sec.~2.2]{lz:io}.
This space is referred to as the space of pseudo invariants of
$G$.

Introduce elements of the superalgebra $\Sc$ by
\ben
q^{}_{ab}=\sum_{i=1}^{1'} z_{ai}z_{bi'}\ts\ta_{i'},\qquad a,b\in\{1,\dots,2m\}.
\een
We combine these elements into the even symmetric square matrix $Q=[q_{ab}]$ so that
\ben
Q=Z\ka^{-1}Z^t,
\een
where $Z=[z_{ai}]$ is the $2m\times (2m+2n)$-matrix, while $Z^t$ is its (usual) transpose.
As pointed out in \cite[Sec.~2.1]{lz:io}, all elements $q^{}_{ab}$ are $G$-invariant
so that
\ben
Y\tss q^{}_{ab}=0 \Fand g\tss q^{}_{ab}=q^{}_{ab}
\een
for all $Y\in\g$ and $g\in G_0$. We will also need the submatrix of $Z$ formed by the even
entries, along with its determinant
\beql{De}
\De=\det[z_{a,n+i}]_{a,i=1}^{2m}.
\eeq
Note that after replacing all odd variables $z_{ai}$ by $0$, the determinant $\det Q$
becomes equal to $(-1)^m\tss\De^2$. Therefore, every monomial
in the expansion of $(-1)^m\det Q-\De^2$ contains at least
two odd generators and so
\ben
\big((-1)^m\det Q-\De^2\big)^{2mn+1}=0.
\een
Let $\Sc[\De^{-1}]$ be the localization of $\Sc$ at $\De$. Define its element $\Om$ by
\beql{om}
\Om=
\Delta^{2n+1}
\sum_{k=0}^{2mn}\binom{n+\tfrac12}{k}
\left(
\frac{(-1)^m\det Q-\Delta^2}{\Delta^2}
\right)^k.
\eeq
According to the main results in \cite[Sec.~3.1]{lz:io}, the element $\Om$
is a homogeneous polynomial of degree $2m(2n+1)$, it
belongs to $\Sc^\g$,
and satisfies
\ben
\Om^{2}
=\bigl((-1)^m\det Q\bigr)^{2n+1}.
\een
Moreover, $\Om$ is a pseudo $G$-invariant as it belongs to
the subspace $\mathcal{S}^{G,\det}$
in \eqref{decin}.

\subsection{The invariant of the symmetric algebra}
\label{subsec:isa}

We will use the invariant \eqref{om} to construct the associated invariant in the symmetric algebra
$\Sr(\g)$. Consider the linear map
\beql{F}
F: \Lambda^2 V\to \g,\qquad e_i\wedge e_j\mapsto \ta_j\tss F_{ij'}.
\eeq
By the symmetry property \eqref{symf}, the map $F$ is a well-defined vector space isomorphism.
We will denote by $F(u,v)$ the image of the element $u\wedge v$ under the map \eqref{F}.
One easily verifies that the map \eqref{F} is a $G$-module isomorphism. Namely,
we have
\ben
[Y,F(u,v)]
=F(Yu,v)+(-1)^{\oY\bar u}F(u,Yv)
\een
for homogeneous \(Y\in\mathfrak g\) and \(u,v\in V\), and
\ben
F(gu,gv)=\operatorname{Ad}(g)F(u,v)=gF(u,v)g^{-1}
\een
for any $g\in G_0$. Here and below we use bars to indicate parities of homogeneous elements.

For all $a,b\in\{1,\dots,2m\}$
introduce the even operators $D_{ab}$
on the vector space $\Sr(\g)\ot \Sc$ by
\beql{dab}
D_{ab}=\sum_{k,l=1}^{1'}(-1)^{\bk\bl}\ta_l F_{kl'}\ot \di_{ak}\di_{bl},
\eeq
where $F_{kl'}$ is understood as the multiplication operator by $F_{kl'}$ on $\Sr(\g)$,
and we use the notation $\di_{ai}=\di/\di z_{ai}$ for the (left) derivative over $z_{ai}$.
We also regard $\Sr(\g)\ot \Sc$ as a $\g$-module with the adjoint action of $\g$ on
$\Sr(\g)$, whereas
the action of $\g$ on $\Sc$ is
defined in \eqref{gact}.

\ble\label{diff operator}
The operator $D_{ab}$
commutes with the action of $G$ on
$\Sr(\mathfrak g)\otimes\mathcal S$. Moreover,
\beql{skewdab}
D_{ab}+D_{ba}=0
\eeq
for all $a,b\in\{1,\dots,2m\}$.
\ele

\bpf
The skew-symmetry property \eqref{skewdab} is immediate from \eqref{symf}
and the relation
\ben
\di_{ak}\di_{bl}=\di_{bl}\di_{ak}(-1)^{\bk\bl}.
\een
Now we verify that the action of $F_{ij}$ on $\Sr(\g)\ot \Sc$ commutes with that
of $D_{ab}$. Note that $F_{ij}$ acts
as the operator $\ad\tss F_{ij}\ot 1+1\ot \pi(F_{ij})$ where
\beql{pif}
\pi(F_{ij})=\sum_{a=1}^{2m}\big(z_{ai}\di_{aj}-z_{aj'}\di_{ai'}(-1)^{\bi\bj+\bj}\ta_i\ta_j\big).
\eeq
The commutator of $\ad\tss F_{ij}\ot 1$ and $D_{ab}$ is the operator
\ben
\sum_{k,l=1}^{1'}(-1)^{\bk\bl}\ta_l [F_{ij},F_{kl'}]\ot \di_{ak}\di_{bl}.
\een
Using the commutation relations between the generators, we simplify this as
\begin{multline}\label{fpa}
\sum_{l=1}^{1'}(-1)^{\bj\bl}\ta_lF_{il'}\ot \di_{aj}\di_{bl}-\sum_{k=1}^{1'}
(-1)^{\bi+\bi\bj+\bj\bk}\ta_{i'}F_{kj}\ot \di_{ak}\di_{bi'}\\
{}-\sum_{l=1}^{1'}(-1)^{\bi\bl+\bi\bj+\bj}\ta_l\ta_i\ta_jF_{j'l'}\ot \di_{ai'}\di_{bl}
+\sum_{k=1}^{1'}(-1)^{\bi\bk}\ta_{j}F_{ki'}\ot \di_{ak}\di_{bj}.
\end{multline}
On the other hand, by \eqref{pif},
\beql{compf}
\big[\pi(F_{ij}),\di_{ak}\big]=-\de_{ik}\di_{aj}(-1)^{\bi\bk+\bj\bk}+
\de_{j'k}\di_{ai'}(-1)^{\bi\bj+\bi\bk+\bj\bk+\bj}\ta_i\ta_j.
\eeq
We have
\ben
\big[1\ot \pi(F_{ij}), D_{ab}\big]=
\sum_{k,l=1}^{1'}(-1)^{\bk\bl}\ta_l F_{kl'}\ot \big[\pi(F_{ij}),\di_{ak}\di_{bl}\big]
(-1)^{(\bi+\bj)(\bk+\bl)}.
\een
Therefore, using \eqref{compf}, we can bring this commutator to the form
\begin{multline}\non
-\sum_{l=1}^{1'}(-1)^{\bj\bl}\ta_lF_{il'}\ot \di_{aj}\di_{bl}+\sum_{k=1}^{1'}
(-1)^{\bi+\bi\bj+\bj\bk}\ta_{i'}F_{kj}\ot \di_{ak}\di_{bi'}\\
{}+\sum_{l=1}^{1'}(-1)^{\bi\bl+\bi\bj+\bj}\ta_l\ta_i\ta_jF_{j'l'}\ot \di_{ai'}\di_{bl}
-\sum_{k=1}^{1'}(-1)^{\bi\bk}\ta_{j}F_{ki'}\ot \di_{ak}\di_{bj},
\end{multline}
which is the negative of \eqref{fpa}, as required.

Finally, we will show that $D_{ab}$ commutes with the action of $G_0$.
Let \(g\in G_0\) and write
\ben
g\tss e_j=\sum_{i=1}^{1'}g_{ij}e_i.
\een
For the induced action on \(\mathcal S\) we have
\ben
g\tss z_{aj}=\sum_{i=1}^{1'}g_{ij}z_{ai}.
\een
Consequently,
\ben
g\tss\partial_{ai}g^{-1}
=\sum_{j=1}^{1'}(g^{-1})_{ij}\partial_{aj},
\een
since both sides are derivations and they act in the same way
on the generators $z_{bk}$.

On the other hand, the \(G_0\)-equivariance of \(F\) gives
\ben
g\ts F(e_i,e_j)
=F(ge_i,ge_j)
=\sum_{k,l =1}^{1'} g_{k i}g_{l j}F(e_k,e_{l}).
\een
Therefore,
\ben
\begin{aligned}
g\tss D_{ab}\tss g^{-1}
&=\sum_{i,j,k,l,r,s=1}^{1'}
g_{ki}g_{l j}(g^{-1})_{bs} (g^{-1})_{ir}
F(e_k,e_{l})\otimes\partial_{bs}\partial_{ar}\\
&=\sum_{r,s=1}^{1'}
F(e_r,e_s)\otimes\partial_{bs}\partial_{ar}=D_{ab},
\end{aligned}
\een
thus completing the proof of the lemma.
\epf

Consider the (noncommutative) Pfaffian of the skew-symmetric matrix $D=[D_{ab}]$
defined by
\ben
\Pf\ts D
=
\frac{1}{2^m m!}
\sum_{\sigma\in \Sym_{2m}}
\operatorname{sgn}\sigma\ts
D_{\sigma(1)\sigma(2)}
\cdots
D_{\sigma(2m-1)\sigma(2m)}.
\een

\bde\label{def:superpf}
The {\em super Pfaffian} is the element $P$ of the symmetric algebra $\Sr(\g)$
defined by
\beql{P}
P=(\Pf\ts D)^{2n+1}(1\ot\Om).
\eeq
\ede

Aa an immediate consequence of Lemma~\ref{diff operator}
and the properties of the invariant \eqref{om}, we get the following.

\bth\label{thm:psymm}
The super Pfaffian $P\in\Sr(\g)$ is $\g$-invariant. Moreover,
$P$ is a homogeneous even element of degree $m(2n+1)$ of the subalgebra
$\Sr(\g)^{G, \det}$.
\qed
\eth

\bex\label{exmnone}
Take $m=n=1$ and use $x_{ai}$ and $\xi_{ai}$ to denote the even and odd generators of $\Sc$,
respectively, so that
\[
\begin{gathered}
Z=\begin{bmatrix}
\ts\xi_{11}&x_{11}&x_{12}&\xi_{12}\\
\ts\xi_{21}&x_{21}&x_{22}&\xi_{22}
\end{bmatrix},
\qquad
\kappa^{-1}=
\begin{bmatrix}
\ts0&0&0&-1\\
\ts0&0&1&0\\
\ts0&1&0&0\\
\ts1&0&0&0
\end{bmatrix},
\\[2pt]
\Delta=x_{11}x_{22}-x_{12}x_{21}.
\end{gathered}
\]
We write odd variables in the order
\(\xi_{11},\xi_{12},\xi_{21},\xi_{22}\).
Calculating the matrix \(Q=Z\kappa^{-1}Z^t\) we get
\begin{align*}
q_{11}&=2x_{11}x_{12}-2\xi_{11}\xi_{12},\\
q_{22}&=2x_{21}x_{22}-2\xi_{21}\xi_{22},\\
q_{12}=q_{21}
&=x_{11}x_{22}+x_{12}x_{21}
  -\xi_{11}\xi_{22}+\xi_{12}\xi_{21}.
\end{align*}
The two terms in \(\det Q=q_{11}q_{22}-q_{12}^2\) are
\begin{align*}
q_{11}q_{22}
&=4x_{11}x_{12}x_{21}x_{22}
  -4x_{21}x_{22}\xi_{11}\xi_{12}\\
&\quad -4x_{11}x_{12}\xi_{21}\xi_{22}
       +4\xi_{11}\xi_{12}\xi_{21}\xi_{22},\\
q_{12}^2
&=(x_{11}x_{22}+x_{12}x_{21})^2\\
&\quad-2(x_{11}x_{22}+x_{12}x_{21})
         (\xi_{11}\xi_{22}-\xi_{12}\xi_{21})
       -2\xi_{11}\xi_{12}\xi_{21}\xi_{22}.
\end{align*}
Set
\ben
\alpha=4x_{21}x_{22}\xi_{11}\xi_{12}
     +4x_{11}x_{12}\xi_{21}\xi_{22}
-2(x_{11}x_{22}+x_{12}x_{21})
    (\xi_{11}\xi_{22}-\xi_{12}\xi_{21})
\een
and
\ben
\beta=\xi_{11}\xi_{12}\xi_{21}\xi_{22}.
\een
Then
\[
-\det Q=\Delta^2+\alpha-6\beta
\]
and
\ben
\alpha^2
=\bigl(32x_{11}x_{12}x_{21}x_{22}
        -8(x_{11}x_{22}+x_{12}x_{21})^2\bigr)
       \xi_{11}\xi_{12}\xi_{21}\xi_{22}
=-8\Delta^2\beta.
\een
Consequently,
\begin{align*}
\Om
&=\Delta^3 \Bigg( 1+\frac{3}{2}\frac{\alpha-6\beta}{\Delta^2}+\frac{3}{8} \Big(\frac{\alpha-6\beta}{\Delta^2}\Big)^2\Bigg)\\
   &=\Delta^3+\frac32\Delta
   \bigl(\alpha-6\beta \bigr)
   +\frac38\Delta^{-1}\alpha^2
   =\Delta^3+\frac32\Delta \alpha
   -12\Delta\beta.
\end{align*}
We have the expansion
\begin{equation*}
 \begin{aligned}
\Om&={}
 x_{11}^{3}x_{22}^{3}
 -3x_{11}^{2}x_{12}x_{21}x_{22}^{2}
+3x_{11}x_{12}^{2}x_{21}^{2}x_{22}
 -x_{12}^{3}x_{21}^{3}
+6\bigl(x_{11}x_{21}x_{22}^{2}-x_{12}x_{21}^{2}x_{22}\bigr)\ts
    \xi_{11}\xi_{12}\\
&+6\bigl(x_{11}^{2}x_{12}x_{22}-x_{11}x_{12}^{2}x_{21}\bigr)\ts
    \xi_{21}\xi_{22}
-3\bigl(x_{11}^{2}x_{22}^{2}-x_{12}^{2}x_{21}^{2}\bigr)\ts
    \xi_{11}\xi_{22}\\
&+3\bigl(x_{11}^{2}x_{22}^{2}-x_{12}^{2}x_{21}^{2}\bigr)\ts
    \xi_{12}\xi_{21}
-12(x_{11}x_{22}-x_{12}x_{21})\ts
       \xi_{11}\xi_{12}\xi_{21}\xi_{22}.
\end{aligned}
\end{equation*}
As defined in \eqref{dab}, the operator $D_{12}$ is given by $D_{12}=\ga_1+\ga_2+\ga_3$,
where
\ben
\bal
\gamma_1&=
F_{22}\bigl(
  \partial_{x_{11}}\partial_{x_{22}}
 -\partial_{x_{12}}\partial_{x_{21}}\bigr),\\
\gamma_2&=-(F_{24}\partial_{x_{21}}+F_{34}\ts\partial_{x_{22}})\ts
      \partial_{\xi_{11}}
 +(F_{21}\partial_{x_{21}}+F_{31}\ts\partial_{x_{22}})\ts
      \partial_{\xi_{12}}\\
&\quad\ {}+(F_{24}\partial_{x_{11}}+F_{34}\partial_{x_{12}})\ts
      \partial_{\xi_{21}}
 -(F_{21}\partial_{x_{11}}+F_{31}\partial_{x_{12}})\ts
      \partial_{\xi_{22}},
\eal
\een
and
\[
{}\ \ \gamma_3=
-F_{14}\ts\partial_{\xi_{11}}\partial_{\xi_{21}}
+F_{11}\bigl(\partial_{\xi_{11}}\partial_{\xi_{22}}
             +\partial_{\xi_{12}}\partial_{\xi_{21}}\bigr)
+F_{41}\ts\partial_{\xi_{12}}\partial_{\xi_{22}}.
\]
Since $\Pf\ts D=D_{12}$, we have
$
P=D_{12}^3(1\otimes\Om).
$
Note the relation
\[
(\partial_{x_{11}}\partial_{x_{22}}
 -\partial_{x_{12}}\partial_{x_{21}})\Delta^s
=s(s+1)\Delta^{s-1},
\]
as a particular case of the Cayley identity.
Applying it for \(s=3,2,1\), we get
\ben
D_{12}^3\De^3= \gamma_1 ^3 \De^3=144\ts F_{22}^3.
\een
As a next step, we compute $\frac32 \ts D_{12}^3\Delta \alpha$ as shown in the table:
\begin{equation*}
\begin{aligned}
& \text{term in }\Omega  ,  \qquad &   \text{image under the action of } D_{12}^3\\
&6x_{11}x_{21}x_{22}^{2}\xi_{11}\xi_{12} ,  \qquad\qquad &72F_{22}(F_{21}F_{34}-F_{24}F_{31}) \\
{}-{}&6x_{12}x_{21}^{2}x_{22}\xi_{11}\xi_{12},  \qquad\qquad & 72F_{22}(F_{21}F_{34}-F_{24}F_{31}) \\
& 6x_{11}^{2}x_{12}x_{22}\xi_{21}\xi_{22},  \qquad\qquad & 72F_{22}(F_{21}F_{34}-F_{24}F_{31}) \\
{}-{}&6x_{11}x_{12}^{2}x_{21}\xi_{21}\xi_{22},  \qquad\qquad & 72F_{22}(F_{21}F_{34}-F_{24}F_{31}) \\
{}-{}&3x_{11}^{2}x_{22}^{2}\xi_{11}\xi_{22},  \qquad\qquad & 36F_{22}^{2}F_{11}+72F_{22}F_{21}F_{34} \\
&3x_{12}^{2}x_{21}^{2}\xi_{11}\xi_{22},  \qquad\qquad&{}-{} 36F_{22}^{2}F_{11}-72F_{22}F_{24}F_{31} \\
& 3x_{11}^{2}x_{22}^{2}\xi_{12}\xi_{21},  \qquad\qquad& {}-{}36F_{22}^{2}F_{11}-72F_{22}F_{24}F_{31} \\
{}-{}&3x_{12}^{2}x_{21}^{2}\xi_{12}\xi_{21},  \qquad\qquad & 36F_{22}^{2}F_{11}+72F_{22}F_{21}F_{34}.
\end{aligned}
\end{equation*}
The combined expression adds up to  \(432\ts F_{22}(F_{21}F_{34}-F_{24}F_{31})\).
Finally,
\ben
D_{12}^{3}\big({-}12\Delta\beta\big)
= D_{12}^{3}\bigl(-12x_{11}x_{22}\xi_{11}\xi_{12}\xi_{21}\xi_{22}\bigr)
+D_{12}^{3}\bigl(12x_{12}x_{21}\xi_{11}\xi_{12}\xi_{21}\xi_{22}\bigr)
\een
which equals
\ben
144\bigl(
   -F_{22}F_{11}^{2}-F_{22}F_{14}F_{41}
   +F_{14}F_{21}F_{31}-F_{41}F_{24}F_{34}
-F_{11}F_{21}F_{34}-F_{11}F_{24}F_{31}
\bigr).
\een
Adding all the contributions we get the formula for the super Pfaffian $P$ as an element of
the symmetric algebra $\Sr(\osp_{2|2})$:
\begin{equation*}
\begin{aligned}
P=144\ts\bigl(&
 F_{22}^{3}-F_{11}^{2}F_{22}-F_{22}F_{14}F_{41}
+3F_{22}F_{21}F_{34}-3F_{22}F_{24}F_{31}\\
&-F_{11}F_{21}F_{34}-F_{11}F_{24}F_{31}
+F_{14}F_{21}F_{31}-F_{41}F_{24}F_{34}
\bigr).
\end{aligned}
\end{equation*}
\eex

\section{Super Pfaffian-type central element}
\label{sec:spce}

Consider the triangular decomposition
\ben
\g=\n_-\oplus\h\oplus \n_+
\een
of the Lie superalgebra $\g$, where the subalgebras $\n_-$ and $\n_+$
are spanned by the elements $F_{ij}$ with $i>j$ and $i<j$, respectively, whereas
$\h$ is spanned by the elements $F_{ii}$ for $i=1,\dots,1'$.
The adjoint action of $\h$ on $\g$
extends to the universal enveloping algebra and
we have the homomorphism
for the $\h$-centralizer,
\ben
\chi:\U(\g)^{\h}\to \U(\h)
\een
which is the projection to the first summand in the direct sum decomposition
\ben
\U(\g)^{\h}= \U(\h)\oplus
\big(\U(\g)^{\h}\cap \U(\g)\ts \n_+\big).
\een
The {\em Harish-Chandra isomorphism}
\beql{chi}
\chi:\Zr(\g)\to \La_{2m|2n}
\eeq
is obtained by
the restriction of $\chi$ to the centre $\Zr(\g)$; see e.g. \cite[Sec.~2.2]{cw:dr}.
To describe the image $\La_{2m|2n}\subset \U(\h)$,
introduce the notation
$\la_i=F_{ii}$ for $i=1,\dots,1'$, so that $\la_{i'}=-\la_i$.
Set
\ben
\ell_i=\la_{i}+\rho_i,\qquad i=1,\dots,n+m,
\een
where $\rho=(\rho_1,\dots,\rho_{n+m})$ is the {\em Weyl vector}
which is the difference between the half-sums of positive even and odd roots,
$\rho=\rho^{}_{\bar 0}-\rho^{}_{\bar 1}$. Explicitly, the components of $\rho$
are given by
\ben
\rho_i=-m+n-i+1,\quad i=1,\dots,n,\Fand \rho_{n+j}=m-j,\quad j=1,\dots,m.
\een
The algebra $\La_{2m|2n}$ is generated by
all supersymmetric polynomials in the sets of
variables $\ell_1^2,\dots,\ell_n^2$ and $\ell_{n+1}^2,\dots,\ell_{n+m}^2$, and
the polynomial $\Pi$ defined in \eqref{polpi}.
Since $\Pi^2$ is a supersymmetric polynomial, the elements of $\La_{2m|2n}$
are polynomials of the form $P_1+\Pi\tss P_2$, where $P_1$ and $P_2$
are supersymmetric.

The super-symmetrization map
\beql{ssym}
\Symm:\Sr(\g)\to\U(\g)
\eeq
is a linear map defined on monomials by the formula
\ben
\Symm(a_1\cdots a_k)
=
\frac{1}{k!}
\sum_{\pi\in \Sym_k}
\ve(\pi;a_1,\ldots,a_k)\ts
a_{\pi(1)}\cdots a_{\pi(k)},
\een
where $a_1,\dots,a_k\in\g$ are homogeneous elements, and
\beql{ks}
\ve(\pi;a_1,\dots,a_k)=(-1)^p
\eeq
is the Koszul sign. The nonnegative integer $p$ counts the number of pairs
of indices $i<j$ such that $\pi(i)>\pi(j)$ and both $a_{\pi(i)}$ and $a_{\pi(j)}$ are odd.
The map \eqref{ssym}
is an even $G$-module isomorphism. Hence, the image of the super Pfaffian $\Symm\tss P$
belongs to the center $\Zr(\g)$. Introduce the normalization constant
\beql{cN}
N=\prod_{k=1}^{2m}
\frac{(2n+k)!}{(k-1)!}
\eeq
and set
\ben
C=\frac{1}{N}\ts \Symm\tss P.
\een

\bth\label{thm:cent}
The Harish-Chandra image of the super Pfaffian-type central element $C$ coincides
with the polynomial $\Pi$.
\eth

\bpf
We will use the automorphism of the Lie superalgebra $\g$
defined on the generators by
\beql{extau}
F^{}_{k\tss l}\mapsto F_{\tilde k\tss \tilde l},
\eeq
where $k\mapsto \tilde k$ is the involution on the set $\{1,\dots,1'\}$
such that
\ben
n+m\mapsto (n+m)',\qquad (n+m)'\mapsto n+m
\een
and $k\mapsto k$ for all $k\ne n+m,(n+m)'$.
By Theorem~\ref{thm:psymm}, the super Pfaffian $P$ is pseudo invariant.
Since the super-symmetrization map is $G_0$-equivariant,
the automorphism \eqref{extau} takes
$C$ to $-C$.
Similarly, $\Pi\mapsto -\Pi$ with respect to
the automorphism of $\U(\h)$
induced by \eqref{extau}.

Now observe that the supersymmetric polynomials in the sets of
variables $\ell_1^2,\dots,\ell_n^2$ and $\ell_{n+1}^2,\dots,\ell_{n+m}^2$
are stable
under the automorphism \eqref{extau}. The Harish-Chandra image $\chi(C)$
is a polynomial in the variables $\ell_1,\dots,\ell_{n+m}$
of degree not exceeding $m(2n+1)$. Therefore,
$\chi(C)$ must be proportional to $\Pi$.
To evaluate the numerical factor, we will compare the coefficients
of the monomial $(\ell_{n+1}\dots\ell_{n+m})^{2n+1}$ in $\chi(C)$ and $\Pi$.
Let
\ben
\overline\chi:\Sr(\g)^{\g}\to \overline\La_{2m|2n}
\een
be the {\em Chevalley isomorphism} obtained as a graded version of \eqref{chi}.
It is clearly sufficient to evaluate the coefficient of the associated monomial
$(\la_{n+1}\dots\la_{n+m})^{2n+1}$ in
the image $\overline\chi(P)$. By applying the map $\overline\chi\ot 1$ to the operator \eqref{dab}
and setting $F_{11}=\dots=F_{nn}=0$, we get the operator
\ben
\sum_{k=n+1}^{n+2m} F_{kk}\ot \di_{ak}\di_{bk'}.
\een
Hence, the matrix $D$ becomes $\overline D\tss F^{\circ}\tss \overline D^{\tss t}$, where
$\overline D=[\di_{a,n+i}]_{a,i=1}^{2m}$ and $F^{\circ}=[\de_{ij'} F_{n+i,n+i}]$
is the antidiagonal $2m\times 2m$ matrix. By the well-known Pfaffian property, $\Pf\tss D$
becomes
\ben
\Pf\ts \overline D\tss F^{\circ}\tss \overline D^t=\det \overline D\cdot \Pf\ts F^{\circ}
=\det \overline D\cdot \la_{n+1}\dots\la_{n+m}.
\een
Observe that by
replacing all odd variables $z_{ai}$ by $0$, the invariant \eqref{om}
becomes $\De^{2n+1}$, where $\De$ is given by \eqref{De}. Therefore,
by Definition~\ref{def:superpf}, we come to evaluating
the constant
\beql{constN}
(\det \overline D)^{2n+1} \De^{2n+1}.
\eeq
By the Cayley identity, we have
\ben
\det \overline D\cdot \De^s=\prod_{\ell=0}^{2m-1}(s+\ell)\cdot\De^{s-1}
\een
thus implying that the constant \eqref{constN} equals $N$ in \eqref{cN} and completing the proof.
\epf

\section{Segal--Sugawara vectors}
\label{sec:ssv}

Equip the Lie superalgebra $\g$ with the standard supertrace form by 
\beql{bform}
\langle A,B\rangle=\tfrac12\operatorname{str}\tss(AB),
\qquad A,B\in\mathfrak g.
\eeq
The form is bilinear, supersymmetric and invariant.
For any homogeneous element $Y\in\g$, we denote by  $\iota_Y$ the
contraction of $\Sr(\g)$ associated with $Y$ via the form \eqref{bform}.
This is a linear map, defined by
$\iota_Y(A)=\langle Y,A\rangle$ for $A\in\g$ and
extended to $\Sr(\g)$ by the super Leibniz rule
\ben
 \iota_Y(AB)
 =(\iota_Y A)B
  +(-1)^{\overline Y\ts\overline A}A(\iota_Y B).
\een

Recall the super-version of the canonical Casimir element for $\g$ and its adjoint action on $\g$.
For homogeneous dual bases $u_\alpha,u^\alpha$ of $\g$ with respect to the form \eqref{bform}
we have
\beql{Cad}
 C_{\mathrm{ad}}:=\sum_\alpha(-1)^{\overline u_\alpha}
 \ad(u_\alpha)\ad(u^\alpha)
=2h^\vee\operatorname{Id}_{\g},
\eeq
where $h^{\vee}=2m-2n-2$.

Consider
the
affine Kac--Moody superalgebra $\wh\g$ associated with $\g$, which is
defined as a central extension
\ben
\wh\g=\g\tss[t,t^{-1}]\oplus\CC K
\een
of the Lie
superalgebra of Laurent polynomials $\g\tss[t,t^{-1}]$.
The commutation relations have the form
\beql{comrelaff}
\big[A[r],B[s]\big]=[A,B][r+s]+r\ts\de_{r,-s}\langle A,B\rangle\ts K,
\eeq
where $A,B\in\g$ and we set $X[r]=Xt^r$.

The {\em vacuum module $V_{k}(\g)$ at the level} $k\in\CC$
is the quotient of the
universal enveloping algebra $\U(\wh\g)$ by the left
ideal generated by $\g[t]$ and $K-k$.
The vacuum module has a vertex algebra structure and is known as
the {\em affine vertex algebra}; see e.g.
\cite{f:lc} and \cite{k:va} for definitions.
In particular, the {\em vacuum vector} $\vac$ is the image of $1\in\U(\wh\g)$ in the quotient.
As a vector space, $V_{k}(\g)$ is isomorphic to the
universal enveloping algebra $\U(t^{-1}\g\tss[t^{-1}])$.

At the {\em critical level} $k=-h^{\vee}$, this vertex algebra
has a large center (the {\em Feigin--Frenkel center}) which
is defined as the subspace
\beql{centsup}
\z(\wh\g)=\{S\in V_{-h^{\vee}}(\g)\ |\ \g[t]\ts S=0\}.
\eeq
The center has the structure of
a commutative associative superalgebra and it
can be regarded as a subalgebra of $\U(t^{-1}\g\tss[t^{-1}])$.
Any element of $\z(\wh\g)$
is called a {\em Segal--Sugawara vector\/}.
The superalgebra $\z(\wh\g)$ is equipped with the derivation $-d/dt$
arising from the vertex algebra structure.

Note that the definition \eqref{centsup} applies in the same form to
some general classes of Lie algebras and superalgebras $\g$.
For various explicit constructions
of generators of the corresponding differential algebras $\z(\wh\g)$ see e.g.
\cite{m:ss}, \cite{mn:ss}, \cite{mr:mm}, \cite{r:iff}, \cite{o:sf}
and references therein.

Our goal is to use
the invariant $P$
introduced in Definition~\ref{def:superpf} to construct
the associated super Pfaffian-type element of the Feigin--Frenkel center $\z(\wh\g)$.
In the case $n=0$ we will recover the Pfaffian-type element in $\z(\wh\oa_{2m})$;
see \cite[Sec.~8.1]{m:so} and \cite{r:nf}.

Consider the affine version of the super-symmetrization map \eqref{ssym},
\beql{ssymaff}
\Symm_{-1}:\Sr(\g)\to\U\big(t^{-1}\g\tss[t^{-1}]\big),
\eeq
which is a linear map
defined on monomials by
\begin{equation}\label{eq:sigma-minus-one}
\Symm_{-1}(a_1\cdots a_k)
=
\frac{1}{k!}
\sum_{\tau\in \Sym_k}
\ve(\tau;a)\ts
a_{\tau(1)}[-1]\cdots a_{\tau(k)}[-1],
\end{equation}
where $a_1,\dots,a_k\in\g$ are homogeneous elements, and
the Koszul sign $\ve(\tau;a)=\ve(\tau;a_1,\ldots,a_k)$ is defined in \eqref{ks}.

We can now state the main result of this section. Recall the super Pfaffian $P$
defined in \eqref{P} and set
\beql{S}
S=\Symm_{-1}(P).
\eeq
We will also regard $S$ as an element of the vacuum module $V_{k}(\g)$ for any $k\in\CC$.

\bth\label{thm:ssvector}
At the critical level $k=-h^{\vee}$, the element $S$
is a Segal--Sugawara vector.
\eth

The proof of Theorem~\ref{thm:ssvector} will be given at the end of this section
following a few preliminary lemmas.

By Theorem~\ref{thm:psymm},
the super Pfaffian $P\in\Sr(\g)$ is a homogeneous even element of degree $d=m(2n+1)$.
Hence it can be written as a sum
\ben
P=\sum_{x}x_1\cdots x_d,
\een
where all $x_i$ are homogeneous elements of $\g$.

\ble\label{lem:double-bracket-contribution}
The following relation holds for any homogeneous element
$Y\in\g${\ts\rm:}
\[
h^\vee\ts\Symm_{-1}(\iota_Y P)
=
\frac{1}{2(d-2)!}\ts
\sum_{x}
\sum_{\pi\in \Sym_d}\ve(\pi;x)\,
\Symm_{-1}\!\Big(
 \big[[Y,x_{\pi(1)}],x_{\pi(2)}\big]\,
 x_{\pi(3)}\cdots x_{\pi(d)}
\Big).
\]
\ele

\bpf
Let \(u_\alpha,u^\alpha\) be homogeneous dual bases of $\g$
as used in \eqref{Cad}.
Since \(P\) is invariant, the supercommutator identity
\(
[\operatorname{ad}(A),\iota_Z]=\iota_{[A,Z]}
\)
gives
\ben
2h^\vee\iota_Y P
=\iota_{C_{\mathrm{ad}}Y}P
=\sum_\alpha(-1)^{\overline u_\alpha}
   \iota_{[u_\alpha,[u^\alpha,Y]]}P
=\sum_\alpha(-1)^{\overline u_\alpha}
   \operatorname{ad}(u_\alpha)
   \bigl(\iota_{[u^\alpha,Y]}P\bigr).
\een
Expand the last term by the super Leibniz rule and use the dual basis identity
\eqref{Cad} to get
\[
\begin{aligned}
\sum_\alpha(-1)^{\overline u_\alpha}
 \big\langle[u^\alpha,Y],x_i\big\rangle[u_\alpha,x_j]
&=\sum_\alpha(-1)^{\overline u_\alpha}
 \big\langle u^\alpha,[Y,x_i]\big\rangle[u_\alpha,x_j]\\
&=\Big[
 \sum_\alpha(-1)^{\overline u_\alpha}
 \big\langle u^\alpha,[Y,x_i]\big\rangle u_\alpha,\ x_j
 \Big]=\big[[Y,x_i],x_j\big].
\end{aligned}
\]
Summing
over all ordered pairs \(i\ne j\) and taking into account the Koszul
signs, we conclude that
\[
2h^\vee\iota_Y P
=
\frac{1}{(d-2)!}
\sum_{x}\sum_{\pi\in \Sym_d}\ve(\pi;x)\,
 \big[[Y,x_{\pi(1)}],x_{\pi(2)}\big]\,
 x_{\pi(3)}\cdots x_{\pi(d)}
\]
which implies the desired relation by applying $\Symm_{-1}$ to both sides.
\epf

\ble\label{lemma bracket}
Let \(a_1,\ldots,a_r\in\mathfrak g\) be homogeneous elements.  Then,
as an element of $\U(t^{-1}\g\tss[t^{-1}])$, the difference
\ben
a_1[-1]\cdots a_r[-1]-\Symm_{-1}(a_1\cdots a_r)
\een
can be written in the form
\begin{multline}
\sum_{k=0}^{r-2}\frac{(r-k-1)!}{r!}
\sum_{\substack{t_1,\ldots,t_k}}
\ \sum_{\substack{u,v\in J\\u<v}}
(-1)^p
a_{t_1}[-1]\cdots a_{t_k}[-1]\\
{}\times\Bigg(\prod_{\substack{s\in J\\s<u}}a_s[-1]\Bigg)
[a_u,a_v][-2]
\Bigg(\prod_{\substack{s\in J\\s>u,\ s\ne v}}a_s[-1]\Bigg),
\non
\end{multline}
where $t_1,\ldots,t_k$ run over all
ordered $k$-tuples of pairwise distinct elements of the set $\{1,\ldots,r\}$, \(J=\{1,\ldots,r\}\setminus\{t_1,\ldots,t_k\}\), and
\[
p=
\sum_{\alpha=1}^{k}\overline a_{t_\alpha}
\sum_{\substack{\ s<t_\alpha\\
s\notin\{t_1,\ldots,t_{\alpha-1}\}}}\overline a_s
+
\overline a_v
\sum_{\substack{\ u<s<v\\
s\notin\{t_1,\ldots,t_k\}}}\overline a_s.
\]
In both products, the factors are ordered by increasing index.
\ele

\bpf
For notational convenience, we will work with
an arbitrary subset \(J\subseteq\{1,\dots,r\}\) of cardinality $m$
and consider the difference
\beql{etaJ}
\eta_J=
\prod_{s\in J}a_s[-1]
-\Symm_{-1}\ts\Big(\prod_{s\in J}a_s\Big),
\eeq
where the factors are ordered by increasing index in both products.
The corresponding statement in the lemma holds trivially for $m=1$
and we will argue by induction on $m$ assuming that $m\geqslant 2$.
By the definition \eqref{eq:sigma-minus-one}, we can write
\begin{equation}
\Symm_{-1}\ts\Big(\prod_{s\in J}a_s\Big)
=
\frac{1}{m}\sum_{v\in J}
(-1)^{p(v)}
a_v[-1]\,
\Symm_{-1}\ts\Big(\prod_{s\in J\setminus\{v\}}a_s\Big),
\label{eq:supersymmetrization-first-factor}
\end{equation}
where
\ben
p(v)=\overline a_v\sum_{s\in J,\ s<v}\overline a_s.
\een
Now fix \(v\in J\) and  move \(a_v[-1]\) to the leftmost position in
the expansion \eqref{eq:supersymmetrization-first-factor}.
Exchanging \(a_v[-1]\) with \(a_u[-1]\)
produces the commutator term
\begin{equation}\label{eq:adjacent-mode-exchange}
(-1)^{p(u,v)}
\Bigg(\prod_{\substack{s\in J\\s<u}}a_s[-1]\Bigg)
[a_u,a_v][-2]
\Bigg(\prod_{\substack{s\in J\\s>u,\ s\ne v}}a_s[-1]\Bigg),
\end{equation}
where
\ben
p(u,v)=\overline a_v\sum_{s\in J,\ u<s<v}\overline a_s.
\een
After \(a_v[-1]\) has been moved to the leftmost position, the
original ordered product takes the form of the sum of the commutator terms
in \eqref{eq:adjacent-mode-exchange} taken over all \(u\in J\)
with \(u<v\), and the remaining term
\[
(-1)^{p(v)}
a_v[-1]\prod_{s\in J\setminus\{v\}}a_s[-1].
\]
Therefore, the difference \eqref{etaJ} can be written as
\ben
\begin{aligned}
\eta_J
{}&={}\frac{1}{m}\sum_{v\in J}
(-1)^{p(v)}
a_v[-1]\eta_{J\setminus\{v\}}\\
{}&+\frac{1}{m}\sum_{\substack{u,v\in J\\u<v}}
(-1)^{p(u,v)}
\Bigg(\prod_{\substack{s\in J\\s<u}}a_s[-1]\Bigg)
[a_u,a_v][-2]
\Bigg(\prod_{\substack{s\in J\\s>u,\ s\ne v}}a_s[-1]\Bigg).
\end{aligned}
\een
By the induction hypothesis,
\begin{multline}
\eta_{J\setminus\{t_1\}}
=
\sum_{k=1}^{m-2}
\frac{(m-k-1)!}{(m-1)!}
\sum_{\substack{t_2,\ldots,t_k\in J\setminus\{t_1\}\\
t_2,\ldots,t_k\ \text{pairwise distinct}}}
\ \sum_{\substack{u,v\in K\\u<v}}
(-1)^{p'}a_{t_2}[-1]\cdots a_{t_k}[-1]\\
{}\quad\times
\Bigg(\prod_{\substack{s\in K\\s<u}}a_s[-1]\Bigg)
[a_u,a_v][-2]
\Bigg(\prod_{\substack{s\in K\\s>u,\ s\ne v}}a_s[-1]\Bigg),
\non
\end{multline}
where \(K=J\setminus\{t_1,\ldots,t_k\}\) and
\[
p'=
\sum_{\alpha=2}^{k}\overline a_{t_\alpha}
\sum_{\substack{\ s<t_\alpha\\
s\notin\{t_1,\ldots,t_{\alpha-1}\}}}\overline a_s
+
\overline a_v
\sum_{\substack{\ u<s<v\\
s\notin\{t_1,\ldots,t_k\}}}\overline a_s.
\]
Since
\[
p=p'+\overline a_{t_1}\sum_{s\in J,\ s<t_1}\overline a_s,
\]
the induction step is complete.
\epf

Given nonnegative integers $p$ and $q$, introduce the subspace
$W_{p,q}\subseteq V_k(\g)$ by
\ben
W_{p,q}
=
\text{span of}\ \big\{
x_1[-r_1]\cdots x_l[-r_l]\tss\vac\big\},
\een
where all $x_i\in\g$,
with the conditions that $l$ does not exceed $p$,
and the $r_i$ run over
positive integers such that
$r_1+\cdots+r_l=q$. We keep the notation $d=m(2n+1)$
for the degree of
the super Pfaffian $P\in\Sr(\g)$ and recall the definition \eqref{S}.

\ble\label{lem:yone}
For any homogeneous $Y\in\g$, the element
\beql{diff}
Y[1]S-(k+h^\vee)\ts\Symm_{-1}(\iota_YP)
\eeq
of the vacuum module $V_k(\g)$
belongs to the subspace $W_{d-2,d-1}$.
\ele

\bpf
By the commutation relations \eqref{comrelaff},
for any homogeneous $x_1,\dots,x_d\in \g$, in the vacuum module $V_k(\g)$ we have
\[
\begin{aligned}
Y[1]x_1[-1]\cdots x_d[-1]\ts\vac&=k\ts\sum_{i=1}^{d}
(-1)^{p(i)}\langle Y,x_i\rangle \,
x_1[-1]\cdots\widehat{x_i[-1]}\cdots x_d[-1]\ts\vac\\
&+\sum_{i=1}^{d}
(-1)^{p(i)}
x_1[-1]\cdots x_{i-1}[-1]\,
[Y,x_i][0]\,
x_{i+1}[-1]\cdots x_d[-1]\ts\vac,
\end{aligned}
\]
where we set
\ben
p(i)=\overline Y\ts\sum_{a<i}\overline x_a,
\een
and the hat indicates the factor to be skipped.
The second sum equals
\begin{multline}
\sum_{1\leqslant i<j\leqslant d}
(-1)^{p(i,j)}\ts x_1[-1]\cdots x_{i-1}[-1]\,
x_{i+1}[-1]\cdots x_{j-1}[-1]\\
{}\times{}\big[[Y,x_i],x_j\big][-1]\,
x_{j+1}[-1]\cdots x_d[-1]\vac,
\non
\end{multline}
where
\ben
p(i,j)=p(i)
+(\overline Y+\overline x_i)\sum_{i<a<j}\overline x_a.
\een
Hence, applying Lemma~\ref{lem:double-bracket-contribution} we can write
the element \eqref{diff} in the form
\begin{multline}
\frac1{d!}\ts\sum_x\sum_{\pi\in \Sym_d}
\sum_{1\leqslant i<j\leqslant d}
\varepsilon(\pi;x)\,
(-1)^{p_{\pi}(i,j)}\\
{}\times\Bigl(
 x_{\pi(1)}[-1]\cdots x_{\pi(i-1)}[-1]\,
 x_{\pi(i+1)}[-1]\cdots x_{\pi(j-1)}[-1]\qquad\qquad\qquad\qquad\qquad\\
 \qquad\qquad\qquad\qquad\qquad\qquad\qquad{}\times \big[[Y,x_{\pi(i)}],x_{\pi(j)}\big][-1]\,
 x_{\pi(j+1)}[-1]\cdots x_{\pi(d)}[-1]\\
{}-
 \Symm_{-1}\!\big(
 x_{\pi(1)}\cdots x_{\pi(i-1)}
 x_{\pi(i+1)}\cdots x_{\pi(j-1)}
 \big[[Y,x_{\pi(i)}],x_{\pi(j)}\big]\,
 x_{\pi(j+1)}\cdots x_{\pi(d)}
 \big)
\Bigr)\vac,
\non
\end{multline}
where
\ben
p_{\pi}(i,j)=\,\overline Y\ts \sum_{a<i}\overline x_{\pi(a)}
+(\overline Y+\overline x_{\pi(i)})\sum_{i<a<j}\overline x_{\pi(a)}.
\een
It remains to apply
Lemma~\ref{lemma bracket} to conclude that
the element \eqref{diff} belongs to the subspace
$W_{d-2,d-1}$.
\epf

\ble\label{lem:embedding}
For any \(p,q\geqslant 0\), we have an even \(G\)-module embedding
\beql{embpq}
W_{p,q}\hookrightarrow
\bigoplus_{r=0}^{\min(p,q)}
\ \bigoplus_{s_1+\cdots+s_r=q}
V^{\otimes 2r},
\eeq
where the direct summands in the second sum are labelled by
the $r$-tuples of positive integers $(s_1,\ldots,s_r)$,
and the term corresponding to $r=0$ is understood as $\CC$.
\ele

\begin{proof}
The super-symmetrization map provides an even
\(G\)-module isomorphism
\[
W_{p,q}\cong
\bigoplus_{r=0}^{\min(p,q)} \Sr^r[q],
\]
where the direct summands are the subspaces of the symmetric algebra
$\Sr(t^{-1}\g[t^{-1}])$ defined by
\ben
\Sr^r[q]=
\text{span of}\ \big\{
x_1[-s_1]\cdots x_r[-s_r]\big\},
\een
all $x_i$ run over elements of $\g$,
with the conditions that
the $s_i$ run over
positive integers such that
$s_1+\cdots+s_r=q$.
The super-symmetrization defines a  \(G\)-module embedding
\ben
\Sr^r\big(t^{-1}\g[t^{-1}]\big)\hra\big(t^{-1}\g[t^{-1}]\big)^{\otimes r}
\een
so that
\[
\Sr^r[q]\hra
\bigoplus_{s_1+\cdots+s_r=q}
\mathfrak g[-s_1]\otimes\cdots\otimes\mathfrak g[-s_r],
\]
summed over the $r$-tuples of positive integers $(s_1,\ldots,s_r)$.
Each space
\ben
\g[-s]=\text{span of}\ \{x[-s]\ |\ x\in\g\}
\een
is a copy of the adjoint \(G\)-module.
The inverse of~\eqref{F}, followed by the embedding
\(\Lambda^2 V\hookrightarrow V^{\otimes 2}\), therefore embeds
each factor into \(V^{\otimes 2}\). Tensoring these embeddings
and taking their direct sum yields the desired embedding \eqref{embpq}.
\end{proof}

\ble\label{vanishing}
Suppose that \(T:\mathfrak g\to W_{p,q}\) is an even linear map satisfying
the conditions
\begin{equation}\label{eq:vanishing-lie-equivariance}
A[0]\ts T(Y)=T\big([A,Y]\big)
\end{equation}
and
\begin{equation}\label{eq:vanishing-group-equivariance}
g\cdot T(Y)=\det(g)\,T\big(\Ad(g)Y\big)
\end{equation}
for all \(A,Y\in\mathfrak g\) and \(g\in G_0\).
Then $T=0$ for all \(p\leqslant d-2\).
\ele

\bpf
Since \(T\) is even, \eqref{eq:vanishing-lie-equivariance} gives
\[
(A\cdot T)(Y)=A[0]\ts T(Y)-T\big([A,Y]\big)=0.
\]
By \eqref{eq:vanishing-group-equivariance},
\[
(g\cdot T)(Y)
=
g\cdot T\bigl(\operatorname{Ad}(g^{-1})Y\bigr)
=
\det(g)\,T(Y).
\]
Hence \(T\) belongs to the space of pseudo invariants
\[
\operatorname{Hom}_{\mathbb C}(\mathfrak g,W_{p,q})^{G,\det}.
\]
Now use
the canonical \(G\)-module isomorphism
\[
W_{p,q}\otimes\mathfrak g^*
\simeq \operatorname{Hom}_{\mathbb C}(\mathfrak g,W_{p,q}),
\qquad
w\otimes f\longmapsto \bigl(Y\mapsto f(Y)w\bigr).
\]
The nondegenerate invariant form \eqref{bform} on \(\mathfrak g\) provides an
even \(G\)-module isomorphism \(\mathfrak g^*\cong\mathfrak g\).
Composing this isomorphism with the inverse of the map~\eqref{F}
and the canonical embedding \(\Lambda^2 V\hookrightarrow
V^{\otimes 2}\), we obtain an even \(G\)-module embedding
$
\mathfrak g^*\hookrightarrow V^{\otimes 2}.
$
Tensoring it with the embedding \eqref{embpq} from
Lemma~\ref{lem:embedding} gives an even \(G\)-module embedding
\beql{wembds}
W_{p,q}\otimes\mathfrak g^*
\hookrightarrow
\bigoplus_{r=0}^{\min(p,q)}
\ \bigoplus_{s_1+\cdots+s_r=q}
V^{\otimes(2r+2)}.
\eeq
It follows from the results of Lehrer and Zhang~\cite[Theorem~5.6\tss(1)]{lz:io} that
\[
\bigl(V^{\otimes N}\bigr)^{G,\det}=0
\qquad\text{for}\quad N<2m(2n+1)=2d.
\]
Since for every component in \eqref{wembds} we have
\[
2r+2\leqslant 2p+2\leqslant 2d-2<2d,
\]
we can conclude that $T=0$ due to the injectivity of the embeddings.
\epf

We are now in a position to complete the proof of the main theorem.

\bpf[Proof of Theorem~\ref{thm:ssvector}]
We need to show that $S\in \z(\wh\g)$. Since the Lie superalgebra $\g$
is simple, we have $\g=[\g,\g]$ and so the condition in \eqref{centsup}
will be satisfied if we show that $Y[0]\tss S=Y[1]\tss S=0$
for all $Y\in\g$
in the vacuum module $V_{-h^{\vee}}(\g)$.

It follows from the definition of the super-symmetrization map \eqref{ssymaff}, that
\begin{equation}
 Y[0]S=\Symm_{-1}\big([Y,P]\big)=0\Fand gS=\det(g)S
 \label{eq:S-invariant}
\end{equation}
for any $Y\in\g$ and $g\in G_0$.
By Lemma~\ref{lem:yone}, the formula
\[
R(Y)=Y[1]S-(k+h^\vee)\ts\Symm_{-1}(\iota_YP)
\]
defines a linear map \(R:\mathfrak g\longrightarrow W_{d-2,d-1}\). We claim that
\beql{Bgact}
B[0]R(Y)=R\big([B,Y]\big)\Fand
gR(Y)=\det(g)R\big(\Ad(g)Y\big)
\eeq
for all \(B,Y\in\mathfrak g\) and \(g\in G_0\).
Indeed, assuming that $B$ and $Y$ are
homogeneous, the affine supercommutation relations give
\ben
B[0]\bigl(Y[1]S\bigr)
=[B[0],Y[1]]S+(-1)^{|B||Y|}Y[1]B[0]S=[B,Y][1]S,
\een
where we used the first relation in \eqref{eq:S-invariant}.
Furthermore, we have the relation
\[
[\operatorname{ad}B,\iota_Y]=\iota_{[B,Y]}
\]
for operators on $\Sr(\g)$.
Applying the operators on both sides to the super Pfaffian \(P\), and using
the property \(B\cdot P=0\), we obtain
\[
B[0]\ts\Symm_{-1}(\iota_YP)
=\Symm_{-1}\bigl(B\cdot(\iota_YP)\bigr)
=\Symm_{-1}(\iota_{[B,Y]}P).
\]
Substituting these two formulas into the definition of \(R\)
yields \(B[0]R(Y)=R([B,Y])\).

For the group action, we have
\(gP=\det(g)P\), while the \(G_0\)-equivariance of \(\Symm_{-1}\)
implies \(gS=\det(g)S\). Since \(g\) sends \(Y[r]\) to \((\operatorname{Ad}(g)Y)[r]\), we derive
that
\[
g\bigl(Y[1]S\bigr)=\det(g)\big(\Ad(g)Y\big)[1]\ts S.
\]
Moreover, the \(G_0\)-invariance of the form gives
\[
(g\iota_Yg^{-1})(X)
=\big\langle Y,\operatorname{Ad}(g^{-1})X\big\rangle
=\big\langle\operatorname{Ad}(g)Y,X\big\rangle.
\]
Thus \(g\iota_Yg^{-1}=\iota_{\operatorname{Ad}(g)Y}\), and consequently,
\[
g\,\Symm_{-1}(\iota_YP)
=\Symm_{-1}\!\left(\iota_{\operatorname{Ad}(g)Y}(gP)\right)
=\det(g)\ts \Symm_{-1}\!\left(\iota_{\operatorname{Ad}(g)Y}P\right).
\]
Substituting this into the definition of \(R\)
completes the verification of \eqref{Bgact}.

As a final step, we apply
Lemma~\ref{vanishing} to conclude that the map $R$ is zero.
Therefore,
\[
Y[1]S=(k+h^\vee)\ts\Symm_{-1}(\iota_YP).
\]
At the critical level, $k=-h^\vee$, and so $Y[1]S=0$, as required.
\epf

A family of Segal--Sugawara vectors $\Phi^{}_{k}$, $k=2,3,\dots$,
for the orthosymplectic Lie superalgebras $\osp_{M|2n}$
was constructed in \cite{mn:ss}, and a different construction was also given
in \cite{r:iff}. As stated in \cite[Conjecture~2.3]{mn:ss},
the vectors $\Phi^{}_{2k}$ with $k=1,2,\dots$ 
generate $\z(\wh\osp_{2m+1|2n})$ as a differential superalgebra.
Using Theorem~\ref{thm:ssvector}, we can now update \cite[Conjecture~2.4]{mnr:hch}
by stating that the vectors $\Phi^{}_{2k}$ with $k=1,2,\dots$ 
together with $S$ generate $\z(\wh\osp_{2m|2n})$ as a differential superalgebra.
Note that an asymptotic version of the first conjecture and its counterpart
for the general linear Lie superalgebras were proved in \cite[Theorem~6.7]{r:iff}.

\section*{Declarations}

\subsection*{Competing interests}
The authors have no competing interests to declare that are relevant to the content of this article.

\subsection*{Acknowledgements}
We gratefully acknowledge the support of
the National Natural Science Foundation of China (grants 12471026 -- Liu and 12571026 -- Zhang),
and the Australian Research Council (grant DP240101572 -- Molev).

\subsection*{Availability of data and materials}
No data was used for the research described in the article.


\bigskip
\bigskip

\small

\noindent
School of Artificial Intelligence\newline
Jianghan University,
Wuhan 430056, Hubei, China\newline
{\tt ming.l1984@gmail.com}

\vspace{5 mm}

\noindent
School of Mathematics and Statistics\newline
University of Sydney,
NSW 2006, Australia\newline
alexander.molev@sydney.edu.au

\vspace{5 mm}

\noindent
School of Mathematics and Statistics\newline
Central China Normal University, Wuhan 430079, Hubei, China\newline
{\tt jzhang@ccnu.edu.cn}

\end{document}